\documentclass[10pt]{article}
\usepackage[UTF8,scheme=plain]{ctex}
\usepackage{url}
\usepackage{geometry}
\usepackage{amssymb}
\usepackage{indentfirst}
\usepackage{amsmath}
\usepackage{amsthm}
\newtheorem{proposition}{Proposition}[section]
\newtheorem{lemma}{Lemma}[section]
\newtheorem{theorem}{Theorem}[section]

\usepackage{mathrsfs}
\title{Two Central Limit Theorems for the Riemann $\zeta$ Function}
\author{Xinhang Ji}
\begin{document}
	\maketitle
\begin{abstract}
	We prove central limit theorems for two smoothed integrals, one of Hardy's $Z$-function and the other of $Z(u)^2-\log(|u|/(2\pi))-2\gamma$. For each fixed real-valued Schwartz weight of integral one, we take the respective smoothing lengths to be $T^{1/4}/L_1$ and $T^{1/2}/L_2$, where $L_j\to\infty$ and $\log L_j=o(\log T)$ as $T\to\infty$. If the center of integration is chosen uniformly from $[T,2T]$, each integral converges in distribution to a standard Gaussian after normalization.
	
	\noindent\textbf{Keywords:} Riemann zeta function, Hardy's $Z$-function, central limit theorem.
\end{abstract}

	\section{Introduction}
	The study of the statistical properties of the zeta function has a long history. In the 1940s Selberg proved his central limit theorem~\cite{selberg,radziwill}, and in the 1970s Montgomery studied the spacing of the zeros of the zeta function~\cite{montgomery}. Random matrices were subsequently used to predict the higher moments of the zeta function~\cite{keatingsnaith}. More recently, these results have been extended from the $t$-aspect to the character aspect in families of $L$-functions~\cite{bui,sound}. Even now that the Riemann hypothesis has been formally verified~\cite{lean}, the predictions of the random matrix model for the higher moments of the zeta function remain unproved~\cite{sound}. Much about the zeta function therefore remains to be explored.
	
	We shall prove two new central limit theorems for the zeta function.
	To study its properties on the critical line, we work with Hardy's $Z$-function~\cite{ivic},
	\[Z(t)=e^{i\theta(t)}\zeta(\frac12+it).\qquad	e^{i\theta(u)}=\pi^{-iu/2}
	\frac{\Gamma(\frac14+\frac{iu}{2})}{|\Gamma(\frac14+\frac{iu}{2})|}\]
	We prove the following two central limit theorems.
	\begin{theorem}
		For any real-valued Schwartz function $W$ satisfying $\int_{\mathbb R}W(x)dx=1 $, define
		\[I_1(W;t,h)= \int_{\mathbb R}W(\frac{u-t}h)Z(u)du\]
		If $ h_1=h_1(T)$ satisfies $ \frac{T^{\frac14}}{h_1}\to\infty,\: \log \frac{T^{\frac14}}{h_1}=o(\log T)$ as $ T\to\infty$, then the following central limit theorem holds.
		\begin{align*}
			&\lim_{T\to\infty}\frac1Tmeas\Bigg[T\le t\le 2T:\frac{I_1(W;t,h_1)}{\sqrt{2\pi h_1}\|W\|_2}>A\Bigg]\\
			=& \frac1{\sqrt{2\pi}}\int_A^\infty e^{-y^2/2}dy
		\end{align*}
	\end{theorem}
	\begin{theorem}
		For any real-valued Schwartz function $W$ satisfying $\int_{\mathbb R}W(x)dx=1 $, define
		\begin{align*}
			I_2(W;t,h)=& \int_{\mathbb R}W(\frac{u-t}h)\Big(Z(u)^2-\log\frac {|u|}{2\pi}-2\gamma\Big)du
		\end{align*}
		If $ h_2=h_2(T)$ satisfies $ \frac{\sqrt T}{h_2}\to\infty,\:\log\frac{\sqrt T}{h_2}=o(\log T)$ as $ T\to\infty$,
		then the following central limit theorem holds.
		\begin{align*}
			&\lim_{T\to\infty}\frac1Tmeas\Bigg[T\le t\le 2T:\frac{I_2(W;t,h_2)}{\sqrt{\frac{16}{\pi }h_2}\|W\|_2\log^{3/2}\frac{\sqrt T}{h_2}}>A\Bigg]\\
			=& \frac1{\sqrt{2\pi}}\int_A^\infty e^{-y^2/2}dy
		\end{align*}
	\end{theorem}
	
	\section{Two Lemmas}
	Fix a real-valued Schwartz function $W$ satisfying $\int_{\mathbb R}W(v)\,dv=1$. Write
	\[
	\widetilde W(x)=\int_{\mathbb R}W(v)e^{ixv}\,dv.
	\]
	Since $W$ is real-valued, Plancherel's formula for the Fourier transform~\cite{fourier} gives
	\[
	\widetilde W(-v)=\overline{\widetilde W(v)},\qquad
	\int_0^\infty|\widetilde W(v)|^2\,dv=\pi\|W\|_2^2.
	\]
	Let $h_1=h_1(T)>0$ and $h_2=h_2(T)>0$, and write
	\[
	L_1=\frac{T^{1/4}}{h_1},\qquad L_2=\frac{\sqrt T}{h_2}.
	\]
	Throughout this section and the rest of the paper, we assume that
	\[
	L_j\to\infty,\qquad \log L_j=o(\log T)
	\qquad(j=1,2).
	\]
	Define the continuous real-valued phase $\theta(u)$ by
	\[
	e^{i\theta(u)}=\pi^{-iu/2}
	\frac{\Gamma(\frac14+\frac{iu}{2})}{|\Gamma(\frac14+\frac{iu}{2})|},
	\qquad \theta(0)=0.
	\]
	Stirling's formula~\cite[\S5.11]{nist} gives
	\[
	\theta(u)=\frac u2\log\frac{u}{2\pi}-\frac u2-\frac\pi8+O(u^{-1})
	\qquad(u\to\infty),
	\]
	where the $r$th derivative of the remainder is $O_r(u^{-1-r})$. Write
	\[
	\chi(z)=\pi^{z-1/2}
	\frac{\Gamma((1-z)/2)}{\Gamma(z/2)},
	\qquad
	\zeta(z)=\chi(z)\zeta(1-z).
	\]
	In what follows we write $d_1(m)=1$ and $d_2(m)=d(m)$, and all vertical contours are oriented upwards.
	
	\begin{lemma}
		For $x>0$, define
		\[
		U(x)=\frac1{2\pi i}\int_{1-i\infty}^{1+i\infty}
		\frac{e^{w^2}}w x^w\,dw.
		\]
		Then, for $u\ge2$, we have
		\[
		Z(u)=2\sum_{n\ge1}\frac1{\sqrt n}
		U\left(\frac1n\sqrt{\frac{u}{2\pi}}\right)
		\cos\bigl(\theta(u)-u\log n\bigr)
		+O(u^{-3/4}),
		\tag{2.1}
		\]
		\[
		Z(u)^2=2\sum_{n\ge1}\frac{d(n)}{\sqrt n}
		U\left(\frac{u}{2\pi n}\right)
		\cos\bigl(2\theta(u)-u\log n\bigr)
		+O(u^{-1/2}\log u).
		\tag{2.2}
		\]
		Both series converge absolutely.
	\end{lemma}
	
	\begin{proof}[Proof]
		Let $s=1/2+iu$ and $j\in\{1,2\}$.
		Shifting the contour in the definition of $U$ shows that $U$ is real-valued and that, for every $B>0$,
		\[
		U(x)\ll_B x^B\quad(0<x\le1),
		\qquad
		U(x)=1+O_B(x^{-B})\quad(x\ge1).
		\]
		The series in the lemma therefore converge absolutely. Define
		\[
		S_j(u)=\sum_{n\ge1}d_j(n)n^{-s}
		U\left(\frac1n\left(\frac{u}{2\pi}\right)^{j/2}\right).
		\]
		Substituting the integral representation of $U$ and interchanging summation and integration on $\Re w=1$, we obtain
		\[
		S_j(u)=\frac1{2\pi i}\int_{(1)}
		\frac{e^{w^2}}w\left(\frac{u}{2\pi}\right)^{jw/2}
		\zeta(s+w)^j\,dw.
		\tag{2.3}
		\]
		Shifting the contour to $\Re w=-1$, we cross $w=0$ and $w=1-s$. The residue theorem gives
		\begin{align*}
			S_j(u)
			={}&\zeta(s)^j+P_j(u)\\
			&+\frac1{2\pi i}\int_{(-1)}
			\frac{e^{w^2}}w\left(\frac{u}{2\pi}\right)^{jw/2}
			\zeta(s+w)^j\,dw.
			\tag{2.4}
		\end{align*}
		Using $\zeta(1+z)=z^{-1}+\gamma+O(z)$, we find that the residues at $w=1-s$ are, respectively,
		\begin{align*}
			P_1(u)
			&=\frac{e^{(1-s)^2}}{1-s}
			\left(\frac{u}{2\pi}\right)^{(1-s)/2},\\
			P_2(u)
			&=\frac{e^{(1-s)^2}}{1-s}
			\left(\frac{u}{2\pi}\right)^{1-s}
			\left(2(1-s)-\frac1{1-s}
			+\log\frac{u}{2\pi}+2\gamma\right).
		\end{align*}
		Since $|e^{(1-s)^2}|=e^{1/4-u^2}$, we have $P_j(u)=O_B(u^{-B})$ for every $B>0$.
		
		Applying the functional equation to the new integral in (2.4) and making the substitution $w\mapsto-w$, we obtain
		\begin{align*}
			S_j(u)
			={}&\zeta(s)^j+P_j(u)\\
			&-\frac1{2\pi i}\int_{(1)}
			\frac{e^{w^2}}w\left(\frac{u}{2\pi}\right)^{-jw/2}
			\chi(s-w)^j\zeta(1-s+w)^j\,dw\\
			={}&\zeta(s)^j+P_j(u)
			-\chi(s)^j\overline{S_j(u)}-\chi(s)^j R_j(u),
			\tag{2.5}
		\end{align*}
		where
		\begin{align*}
			D_j(u,w)
			&=\frac{\chi(s-w)^j}
			{\chi(s)^j(u/(2\pi))^{jw}}-1,\\
			R_j(u)
			&=\frac1{2\pi i}\int_{(1)}
			\frac{e^{w^2}}w\left(\frac{u}{2\pi}\right)^{jw/2}
			\zeta(1-s+w)^j D_j(u,w)\,dw.
		\end{align*}
		
		We now estimate $R_j(u)$. Stirling's formula gives, for $|\Re w|\le1$ and $|\Im w|\le\sqrt u$,
		\[
		\log\frac{\chi(s-w)}{\chi(s)}
		-w\log\frac{u}{2\pi}
		=O\left(\frac{|w|+|w|^2}{u}\right).
		\]
		When $\sqrt u<|\Im w|\le u/2$, the estimate for the modulus in Stirling's formula gives $D_j(u,w)=O_j(1)$. Thus, on $\Re w=\pm1$, the Gaussian decay of $e^{w^2}$ gives
		\[
		\int_{(\pm1)}
		\left|\frac{e^{w^2}}wD_j(u,w)\right|\,|dw|
		\ll_j u^{-1}.
		\tag{2.6}
		\]
		Here the contribution from $|\Im w|>u/2$ is smaller than any negative power of $u$, since $\chi(s-w)$ grows at most polynomially on these two vertical lines.
		
		Expand the absolutely convergent Dirichlet series in $R_j(u)$. For the terms with $n\le(u/(2\pi))^{j/2}$, shift the contour to $\Re w=-1$. For the remaining terms, keep it on $\Re w=1$.
		Since $D_j(u,0)=0$, the singularity at $w=0$ is removable. The only pole crossed is at $w=s-1$, of order at most $j$. The rapid decay of $e^{(s-1)^2}$ in the imaginary direction shows that the sum of these residues is $O_B(u^{-B})$.
		By (2.6),
		\begin{align*}
			|R_j(u)|
			\ll_j{}&\frac1u\left[
			\left(\frac{u}{2\pi}\right)^{-j/2}
			\sum_{n\le(u/(2\pi))^{j/2}}d_j(n)n^{1/2}\right.\\
			&\left.\qquad+
			\left(\frac{u}{2\pi}\right)^{j/2}
			\sum_{n>(u/(2\pi))^{j/2}}d_j(n)n^{-3/2}
			\right]+O_{j,B}(u^{-B})\\
			\ll_j{}&u^{j/4-1}\log^{j-1}u.
			\tag{2.7}
		\end{align*}
		The last step uses only $\sum_{n\le x}d_j(n)\ll_j x\log^{j-1}(2x)$ and partial summation.
		
		Substituting (2.7) into (2.5) and using $\chi(1/2+iu)=e^{-2i\theta(u)}$, we obtain
		\begin{align*}
			Z(u)^j
			&=e^{ij\theta(u)}S_j(u)
			+e^{-ij\theta(u)}\overline{S_j(u)}
			+O_j\left(u^{j/4-1}\log^{j-1}u\right)\\
			&=2\sum_{n\ge1}\frac{d_j(n)}{\sqrt n}
			U\left(\frac1n\left(\frac{u}{2\pi}\right)^{j/2}\right)
			\cos\bigl(j\theta(u)-u\log n\bigr)
			+O_j\left(u^{j/4-1}\log^{j-1}u\right).
		\end{align*}
		Taking $j=1,2$ in turn gives (2.1) and (2.2), respectively.
	\end{proof}

	\begin{lemma}
		Fix a real-valued $\omega\in C_c^\infty((1/2,3))$ such that $\omega=1$ on $[3/4,9/4]$. Define
		\begin{align*}
			\Psi_1(m,u)
			={}&u\operatorname{arsinh}\left(\left(m+\frac12\right)
			\sqrt{\frac{\pi}{2u}}\right)
			+\frac\pi2\left(m+\frac12\right)
			\sqrt{\left(m+\frac12\right)^2+\frac{2u}{\pi}},\\
			\Psi_2(m,u)
			={}&2u\operatorname{arsinh}\sqrt{\frac{\pi m}{2u}}
			+\sqrt{2\pi mu+\pi^2m^2}+\frac\pi4.
			\tag{2.8}
		\end{align*}
		Uniformly for $T\le t\le2T$, we have
		\begin{align*}
			I_1(W;t,h_1)
			={}&2\sum_{0\le m\le T^{1/3}}(-1)^{m(m+1)/2}
			\int_0^\infty W\left(\frac{u-t}{h_1}\right)\omega(u/T)
			\frac{\cos\Psi_1(m,u)}
			{\bigl((m+1/2)^2+2u/\pi\bigr)^{1/4}}\,du\\
			&+O_W\left(h_1T^{-3/4}+T^{-10}\right),
			\tag{2.9}\\
			I_2(W;t,h_2)
			={}&2\sum_{1\le m\le T^{1/10}}\frac{(-1)^m d(m)}{m^{1/4}}
			\int_0^\infty W\left(\frac{u-t}{h_2}\right)\omega(u/T)
			\frac{\cos\Psi_2(m,u)}{(m+2u/\pi)^{1/4}}\,du\\
			&+O_W\left(h_2T^{-1/2}\log T+T^{-10}\right).
			\tag{2.10}
		\end{align*}
	\end{lemma}
	
	\begin{proof}[Proof]
		Since $ e^{s^2}/s$ is odd, we have
		\[
		U(x)+U(1/x)=1,\qquad U(1)=\frac12.
		\tag{2.11}
		\]
		For fixed $r\ge0$ and $B>0$, the function $(x\,d/dx)^rU(x)$ is $O_{r,B}(x^B)$ for $0<x\le1$ and is bounded for $x\ge1$.
		By the rapid decay of $W$, we may insert $\omega(u/T)$ in $I_j$ and restrict the integral to $(0,\infty)$, with an error of $O_{W,B}(T^{-B})$.
		
		Choose a real-valued $\eta\in C_c^\infty((1/16,16))$ such that $\eta=1$ on $[1/8,8]$.
		After substituting the formulas from Lemma 2.1, we may insert $\eta(m(t/(2\pi))^{-j/2})$ in the sum. On the range where $1-\eta$ is nonzero,
		\begin{align*}
			\partial_u\bigl(j\theta(u)-u\log m\bigr)
			&=\log\frac{(u/(2\pi))^{j/2}}m+O(T^{-2}),\\
			\left|\partial_u\bigl(j\theta(u)-u\log m\bigr)\right|
			&\ge\frac12\log2.
			\tag{2.12}
		\end{align*}
		Repeated integration by parts in $u$, together with the bound
		\[
		\sum_{m\ge1}\frac{d_j(m)}{\sqrt m}
		\left|\left(u\frac{\partial}{\partial u}\right)^r
		U\left(\frac1m\left(\frac{u}{2\pi}\right)^{j/2}\right)\right|
		\ll_r T^{j/4}\log^{j-1}T,
		\]
		gives an error of $O_{W,R}(h_j^{1-R}T^{j/4}\log^{j-1}T)$. Since $h_j=T^{j/4+o(1)}$, a sufficiently large fixed $R$ makes this $O_W(T^{-10})$.
		With $\eta$ in place, all the summation formulas below apply to smooth functions compactly supported on the positive real axis.
		
		Insert $(-1)^m e^{i\pi m^2}=1$ in (2.1) and apply the Poisson summation formula~\cite{fourier} in the form
		\[
		\sum_{m\in\mathbb Z}(-1)^mF(m)
		=\sum_{\ell\in\mathbb Z}\int_{\mathbb R}
		F(x)e^{2\pi i(\ell+1/2)x}\,dx.
		\tag{2.13}
		\]
		Pair the terms with $\ell=m$ and $\ell=-m-1$. Their phases are
		\[
		\theta(u)-u\log x+\pi x^2
		\pm2\pi\left(m+\frac12\right)x.
		\]
		The stationary points for the plus and minus signs are $x_-$ and $x_+$, respectively, where
		\[
		x_\pm=\frac{\sqrt{(m+1/2)^2+2u/\pi}\pm(m+1/2)}2,
		\qquad x_+x_-=\frac{u}{2\pi}.
		\tag{2.14}
		\]
		The second derivative is $2\pi+u/x^2>0$. Evaluating at the stationary points and adding the $\pi/4$ from the stationary phase formula~\cite[Ch.~VIII]{stein}, we obtain the respective phases
		\[
		\pm\Psi_1(m,u)-\frac\pi2\left(m+\frac12\right)^2+\frac\pi8+O(T^{-1}).
		\tag{2.15}
		\]
		Dropping $O(T^{-1})$ introduces an error of $O(T^{-5/4})$ in each term. The exponential of the constant phase is $(-1)^{m(m+1)/2}$. After accounting for $2\Re$ in (2.1), the respective coefficients of the two terms are
		\[
		\frac{2}{\bigl((m+1/2)^2+2u/\pi\bigr)^{1/4}}
		U\left(\frac{\sqrt{u/(2\pi)}}{x_\mp}\right)
		\eta\left(x_\mp\sqrt{\frac{2\pi}{t}}\right).
		\tag{2.16}
		\]
		When $m\le T^{1/3}$, both values of $\eta$ equal $1$. By (2.11) and (2.14), the two values of $U$ also sum to $1$, giving the main term in (2.9).
		
		Set $x=\sqrt T z$. When $|\ell+1/2|\le C\sqrt T$, the change of variables gives a prefactor of $T^{1/4}$, and the phase is $T$ times a function whose derivatives are uniformly bounded and whose second derivative at the stationary point has a uniform positive lower bound.
		The stationary phase formula gives a remainder of $O(T^{-5/4})$ for each term. For the remaining $\ell$, repeated integration by parts suffices.
		Thus, after integration, the sum of these remainders is $O_W(h_1T^{-3/4})$.
		For $T^{1/3}<m\le C\sqrt T$, retain the factor $U\eta$ in (2.16) and use
		\[
		\partial_u\Psi_1(m,u)
		=\operatorname{arsinh}\left(\left(m+\frac12\right)
		\sqrt{\frac{\pi}{2u}}\right)
		\asymp\frac{m+1/2}{\sqrt T}
		\tag{2.17}
		\]
		to integrate by parts in $u$. Each term is
		\[
		\ll_{W,R}h_1T^{-1/4}
		\left(1+\frac{h_1(m+1/2)}{\sqrt T}\right)^{-R}.
		\]
		Here the $r$th derivative of the amplitude with respect to $u$ is $O_r(T^{-1/4-r})$, and
		$\partial_u^r\Psi_1(m,u)\ll_r(m+1/2)T^{1/2-r}$, so the implied constant is independent of $m$. Summing gives
		\[
		\ll_{W,R}h_1T^{-1/4}
		\left(\frac{\sqrt T}{h_1}\right)^R T^{(1-R)/3}
		=T^{1/3-R/12}L_1^{R-1}.
		\tag{2.18}
		\]
		Taking a sufficiently large fixed $R$ and using $L_1=T^{o(1)}$, we bound this by $O_W(T^{-10})$. Adding the remainder in (2.1) gives (2.9).
		
		Insert $e^{2\pi im}=1$ in (2.2) and apply the Vorono\"i summation formula for the divisor function~\cite{jutila},
		\begin{align*}
			\sum_{m\ge1}d(m)F(m)
			={}&\int_0^\infty(\log x+2\gamma)F(x)\,dx\\
			&+\sum_{m\ge1}d(m)\int_0^\infty F(x)
			\bigl(4K_0(4\pi\sqrt{mx})-2\pi Y_0(4\pi\sqrt{mx})\bigr)\,dx.
			\tag{2.19}
		\end{align*}
		To obtain this formula, shift the contour in
		\[
		\frac1{2\pi i}\int_{(2)}
		\left(\int_0^\infty F(x)x^{w-1}\,dx\right)\zeta(w)^2\,dw
		\]
		to $\Re w=-1$. The residue at $w=1$ gives the first term in (2.19).
		In the new integral, apply the functional equation, expand $\zeta(1-w)^2$, and use the identity
		\begin{align*}
			&\int_0^\infty
			\bigl(4K_0(4\pi\sqrt v)-2\pi Y_0(4\pi\sqrt v)\bigr)v^{z-1}\,dv\\
			&\qquad=2^{1-2z}\pi^{-2z}\Gamma(z)^2(1+\cos\pi z)
			=\chi(1-z)^2,
			\qquad 0<\Re z<\frac14,
			\tag{2.20}
		\end{align*}
		to obtain the remaining terms. Equation (2.20) follows from the Mellin integrals for $K_0,Y_0$ and the reflection formula for $\Gamma$.
		Since $F$ is smooth and compactly supported on the positive real axis, its Mellin transform decays rapidly in fixed vertical strips. We may therefore shift the contour corresponding to (2.20) to $\Re z=2$.
		
		The phase of the integral outside the sum in (2.19) is
		\[
		2\theta(u)-u\log x+2\pi x.
		\]
		At $x=u/(2\pi)$, the first derivative vanishes, the second derivative is $4\pi^2/u$, and the phase is $-\pi/4+O(T^{-1})$.
		Since $U(1)=1/2$, including the stationary phase factor and $2\Re$ gives the value of the integral as
		\[
		\log\frac{u}{2\pi}+2\gamma+O(T^{-1}\log T).
		\tag{2.21}
		\]
		The main term cancels the function subtracted in $I_2$.
		
		For $x\asymp T$, the $K_0$ term decays exponentially. For $Y_0$, the large-argument expansion~\cite[\S\S10.17, 10.40]{nist} gives
		\[
		-2\pi Y_0(4\pi\sqrt v)
		=\frac{v^{-1/4}}{\sqrt2}
		\sum_{\pm}e^{\pm i(4\pi\sqrt v+\pi/4)}
		\bigl(1+O(v^{-1/2})\bigr).
		\tag{2.22}
		\]
		The two remainder terms are complex conjugates, and their $r$th derivatives are both $O_r(v^{-1/2-r})$.
		The phases of the two terms are
		\[
		2\theta(u)-u\log x+2\pi x\pm4\pi\sqrt{mx},
		\]
		with stationary points $x_-$ and $x_+$, respectively, where
		\[
		x_\pm=\frac14\bigl(\sqrt{m+2u/\pi}\pm\sqrt m\bigr)^2,
		\qquad x_+x_-=\left(\frac{u}{2\pi}\right)^2.
		\tag{2.23}
		\]
		Both second derivatives are positive. Evaluating at the stationary points and adding the constant phases from (2.22) and the stationary phase factor gives
		\[
		\pm\Psi_2(m,u)-\pi m+O(T^{-1}).
		\tag{2.24}
		\]
		Dropping $O(T^{-1})$ from the phase introduces an error of $O(T^{-5/4}m^{-1/4})$ in each term. After accounting for $2\Re$, both terms contain $(-1)^m\cos\Psi_2(m,u)$, with respective coefficients
		\[
		\frac{2m^{-1/4}}{(m+2u/\pi)^{1/4}}
		U\left(\frac{u}{2\pi x_\mp}\right)
		\eta\left(\frac{2\pi x_\mp}{t}\right).
		\tag{2.25}
		\]
		When $m\le T^{1/10}$, both values of $\eta$ equal $1$. By (2.11) and (2.23), the two values of $U$ sum to $1$, giving the main term in (2.10).
		
		For $1\le m\le CT$, set $x=Tz$ and write the phase as $T$ times a function whose second derivative at the stationary point has a uniform positive lower bound.
		Applying the stationary phase formula separately to the two terms in (2.22) gives a remainder of $O(T^{-5/4}m^{-1/4})$. The $O((mx)^{-1/2})$ term contributes $O(T^{-3/4}m^{-3/4})$ to the leading coefficient. Thus
		\[
		\sum_{m\le CT}d(m)
		\left(T^{-5/4}m^{-1/4}+T^{-3/4}m^{-3/4}\right)
		\ll T^{-1/2}\log T.
		\tag{2.26}
		\]
		For $m>CT$, the phase has no stationary point in the interval of integration. Repeated integration by parts bounds the entire tail by $O_W(T^{-10})$.
		For $T^{1/10}<m\le CT$, retain the factor $U\eta$ in (2.25) and use
		\[
		\partial_u\Psi_2(m,u)=2\operatorname{arsinh}\sqrt{\frac{\pi m}{2u}}
		\asymp\sqrt{\frac mT}
		\tag{2.27}
		\]
		to integrate by parts in $u$. The $r$th derivative of the amplitude with respect to $u$ is $O_r(m^{-1/4}T^{-1/4-r})$, and
		$\partial_u^r\Psi_2(m,u)\ll_r\sqrt m\,T^{1/2-r}$, so the resulting tail is
		\begin{align*}
			&\ll_{W,R}h_2T^{-1/4}
			\sum_{m>T^{1/10}}\frac{d(m)}{m^{1/4}}
			\left(1+\frac{\sqrt m}{L_2}\right)^{-R}\\
			&\ll_{W,R}h_2T^{-1/4}L_2^R T^{3/40-R/20}\log T
			=T^{13/40-R/20}L_2^{R-1}\log T.
			\tag{2.28}
		\end{align*}
		For a sufficiently large fixed $R$, this is $O_W(T^{-10})$. Multiplying (2.26) by $O_W(h_2)$ and adding the remainders in (2.21) and (2.2) gives (2.10).
	\end{proof}
	\subsection{Discussion of Lemma 2.2}
	The use of Poisson summation and divisor Vorono\"i summation after inserting $(-1)^m e^{i\pi m^2}=1$ and $e^{2\pi im}=1$ reflects the modular transformations of the theta function and the weight-$0$ Eisenstein series~\cite{fourier,iwaniec}. In both cases, translation and inversion combine to give
	\[
	z\longmapsto-\frac1{z+1},\qquad
	\begin{pmatrix}0&-1\\1&1\end{pmatrix}\in\mathrm{SL}_2(\mathbb Z).
	\]
	In the theta-function case, corresponding to $ Z(u)$,
	\[
	\sum_{m\in\mathbb Z}e^{\pi i m^2z}
	=\frac1{\sqrt{-i(z+1)}}
	\sum_{m\in\mathbb Z}e^{-\pi i(m+1/2)^2/(z+1)}
	\qquad(\Im z>0),
	\]
	where the square root is taken on the principal branch and the half-integer frequencies agree with (2.13). In the Eisenstein series case, corresponding to $ Z(u)^2$, the completed series
	\[
	E^*(z,s)=\frac{\pi^{-s}\Gamma(s)}2
	\sum_{\substack{(c,d)\in\mathbb Z^2\\(c,d)\ne(0,0)}}
	\frac{(\Im z)^s}{|cz+d|^{2s}}
	\qquad(\Im z>0,\ \Re s>1)
	\]
	satisfies, after meromorphic continuation,
	\[
	E^*\left(-\frac1{z+1},\frac12\right)=E^*\left(z,\frac12\right).
	\]
	At $s=1/2$, the arithmetic coefficients of the nonconstant Fourier terms are $d(m)$, and the corresponding Dirichlet series is $\zeta(w)^2$, giving (2.19).
	The factors $(-1)^m e^{\pi i m^2}=1$ and $e^{2\pi im}=1$ inserted in the proof reflect this translation. Applying stationary phase to the transformed integrals then gives $\Psi_1(m,u)$, $\Psi_2(m,u)$, and the remainders in the lemma.
	
	\section{proof of theorem1.1}
	Write
	\[
	\epsilon_m=(-1)^{m(m+1)/2}\quad(m\in\mathbb Z).
	\]
	\begin{proposition}
		Define $y_m(t)=m+\frac12-2\sqrt{\frac{t}{2\pi}}$ and
		\begin{align*}
			V_1(m;t)
			=&
			\sqrt2\,h_1
			\left(\frac{t}{2\pi}\right)^{-1/8}
			{y_m(t)^{-1/4}}
			\\
			&\times
			\Re\Bigg[
			\exp\Bigg(
			i\Big(
			\frac{4\pi}{3}
			\big(\frac{t}{2\pi}\big)^{1/4}
			y_m(t)^{3/2}
			-\frac{\pi}{4}
			\Big)
			\Bigg)
			\overline{
				\widetilde W\left(
				h_1\sqrt{y_m(t)}
				\left(\frac{t}{2\pi}\right)^{-1/4}
				\right)
			}
			\Bigg].
		\end{align*}
		\[J_1(t)=\sum_{1<y_m(t)\le2L_1^4}\epsilon_m V_1(m;t)\]
		
		Then
		\[
		\frac1T\int_T^{2T}
		\bigl|I_1(W;t,h_1)-J_1(t)\bigr|^2\,dt
		\ll_W\frac{h_1}{L_1}.
		\]
		In particular, the right-hand side is $o(h_1)$.
	\end{proposition}
	
	\begin{proposition}
		Define $ \sigma_1(T)^2=2\pi h_1\|W\|_2^2$. Then, for every fixed integer $k\ge1$,
		\[\frac1T\int_T^{2T}\Bigg(\frac{J_1(t)}{\sigma_1(T)}\Bigg)^k dt=\left\{\begin{matrix}
			\frac{k!}{2^{ k/2}( k/2)!} +o_{W,k}(1) ;& k\:even\\
			o_{W,k}(1) ;& k\: odd
		\end{matrix}\right.\]
	\end{proposition}
	\subsection{Proof of Proposition 3.1}
	
	\begin{proof}[Proof]
		Choose a real-valued even function $\beta\in C_c^\infty((-2,2))$ such that $\beta=1$ on $[-1,1]$.
		When $m\asymp T^{1/3}$, we have $h_1|\partial_u\Psi_1(m,u)|\asymp T^{1/12}/L_1=T^{1/12+o(1)}$.
		Repeated integration by parts in $u$ allows us to replace the cutoff in (2.9) by $\beta((m+1/2)/T^{1/3})$, with an error of $O_W(T^{-10})$.
		By $\epsilon_m=\sqrt2\cos(\pi(m+1/2)/2)$ and the Poisson summation formula, every smooth, compactly supported function $F$ satisfies
		\[
		\sum_{m\in\mathbb Z}\epsilon_mF\left(m+\frac12\right)
		=\frac1{\sqrt2}\sum_{m\in\mathbb Z}\epsilon_m
		\int_{\mathbb R}F(x)e^{-i\pi(m+1/2)x}\,dx,
		\tag{3.1}
		\]
		Using $\Psi_1(-m-1,u)=-\Psi_1(m,u)$ to extend the sum in (2.9) to all integers, we obtain
		\begin{align*}
			I_1(W;t,h_1)
			={}&\sum_{m\in\mathbb Z}\epsilon_m
			\int_0^\infty W\left(\frac{u-t}{h_1}\right)\omega(u/T)
			\mathcal A(m,u)\,du
			+O_W(h_1T^{-3/4}+T^{-10}),\\
			\mathcal A(m,u)
			={}&\frac1{\sqrt2}\int_{\mathbb R}
			\frac{\beta(x/T^{1/3})}{(x^2+2u/\pi)^{1/4}}
			e^{i(\Psi_1(x-1/2,u)-\pi(m+1/2)x)}\,dx.
			\tag{3.2}
		\end{align*}
		The amplitude in the integral is even and the phase is odd, so $\mathcal A(m,u)$ is real.
		
		Direct differentiation gives
		\begin{align*}
			\partial_x\Psi_1(x-1/2,u)
			&=\pi\sqrt{x^2+\frac{2u}{\pi}},\\
			\partial_x^3\Psi_1(x-1/2,u)
			&=\frac{2u}{(x^2+2u/\pi)^{3/2}}\asymp T^{-1/2}
			\qquad(|x|\le2T^{1/3}).
			\tag{3.3}
		\end{align*}
		Set $x=T^{1/6}v$.
		When $T^{1/6}|y_m(u)|\le1$, apply the third derivative estimate. When $y_m(u)<0$, the first derivative of the phase is of order $T^{1/6}|y_m(u)|+v^2$, and we integrate by parts repeatedly. When $y_m(u)>T^{-1/6}$, make the further substitution $v=(T^{1/6}y_m(u))^{1/2}z$ and apply stationary phase. Thus, for any fixed $R>1$,
		\[
		|\mathcal A(m,u)|\ll_R
		\begin{cases}
			T^{-1/12}(1+T^{1/6}|y_m(u)|)^{-R},&y_m(u)\le0,\\
			T^{-1/12}(1+T^{1/6}y_m(u))^{-1/4},&0<y_m(u)\le2.
		\end{cases}
		\tag{3.4}
		\]
		
		When $y_m(u)>0$, the two stationary points are $\pm\sqrt{(m+1/2)^2-2u/\pi}$. Denote the absolute value of the phase at these points by
		\begin{align*}
			\Omega(m,u)
			={}&\frac\pi2\left(m+\frac12\right)
			\sqrt{\left(m+\frac12\right)^2-\frac{2u}{\pi}}\\
			&-u\operatorname{arcosh}\left(\left(m+\frac12\right)
			\sqrt{\frac{\pi}{2u}}\right).
			\tag{3.5}
		\end{align*}
		For $y_m(u)\ge1/2$, the stationary phase formula gives
		\begin{align*}
			\mathcal A(m,u)
			={}&\frac{2\beta\left(\sqrt{(m+1/2)^2-2u/\pi}/T^{1/3}\right)}
			{((m+1/2)^2-2u/\pi)^{1/4}}
			\cos\left(\Omega(m,u)-\frac\pi4\right)\\
			&+O\left(T^{-3/8}y_m(u)^{-7/4}\right).
			\tag{3.6}
		\end{align*}
		To estimate the remainder, set $x=\sqrt{(m+1/2)^2-2u/\pi}\,z$.
		The factor multiplying the phase is of order $T^{1/4}y_m(u)^{3/2}$, and the amplitude after the change of variables is of order $\sqrt{y_m(u)}$. The remainder is therefore
		\[
		O\left(\sqrt{y_m(u)}
		\bigl(T^{1/4}y_m(u)^{3/2}\bigr)^{-3/2}\right)
		=O\left(T^{-3/8}y_m(u)^{-7/4}\right).
		\]
		This estimate remains valid as the stationary point approaches the boundary of the support of $\beta$. Once the stationary point leaves the support, integration by parts in $x$ suffices.
		Equations (3.4) and (3.6) also give $\sum_m|\mathcal A(m,u)|\ll1$.
		
		By the rapid decay of $W$, we may insert a smooth cutoff in the $u$-integral that restricts it to $|u-t|\le2T^{1/3}$ and equals one for $|u-t|\le T^{1/3}$. The error is $O_W(T^{-10})$.
		The $r$th derivative of this cutoff is $O_r(T^{-r/3})$, smaller than the scale of the corresponding derivative of $W$ in the integral. In this range,
		\[
		y_m(u)=y_m(t)+O(T^{-1/6}).
		\tag{3.7}
		\]
		We estimate the sum in (3.2) over the three ranges $y_m(t)\le1$, $1<y_m(t)\le2L_1^4$, and $y_m(t)>2L_1^4$.
		
		By (3.4), for each $u$ there are at most two terms with $0<y_m(u)\le2$. For $y_m(u)\le0$, the sum of the absolute values is controlled by the contribution for which $y_m(u)$ is closest to zero.
		Since $dy_m(u)/du=-1/\sqrt{2\pi u}$, changing variables for each $m$ and then summing gives
		\begin{align*}
			&\frac1T\int_{T/2}^{3T}
			\left(\sum_{y_m(u)\le2}|\mathcal A(m,u)|\right)^2\,du\\
			&\qquad\ll T^{-1/6}\left[
			\int_0^2(1+T^{1/6}v)^{-1/2}\,dv
			+\int_0^\infty(1+T^{1/6}v)^{-2R}\,dv\right]
			\ll T^{-1/4}.
			\tag{3.8}
		\end{align*}
		Applying the Cauchy--Schwarz inequality to the $u$-integral and reversing the order of integration in $t,u$, we obtain from (3.7) and (3.8)
		\begin{align*}
			&\frac1T\int_T^{2T}\left|
			\sum_{y_m(t)\le1}\epsilon_m
			\int_0^\infty W\left(\frac{u-t}{h_1}\right)\omega(u/T)
			\mathcal A(m,u)\,du\right|^2\,dt\\
			&\qquad\ll_W h_1^2T^{-1/4}=\frac{h_1}{L_1}.
			\tag{3.9}
		\end{align*}
		
		For $y_m(t)>2L_1^4$, summing the remainders in (3.6) and integrating gives $O_W(h_1T^{-3/8})$. For the main term, we have
		\[
		\partial_u\Omega(m,u)
		=-\operatorname{arcosh}\left(\left(m+\frac12\right)
		\sqrt{\frac{\pi}{2u}}\right).
		\tag{3.10}
		\]
		On the set where $\beta$ is nonzero, the absolute value of this derivative is of order $T^{-1/4}\sqrt{y_m(u)}$.
		The $r$th derivative with respect to $u$ of the coefficient of the cosine is $O_r(T^{-1/8}y_m(u)^{-1/4}(T^{-1/2}/y_m(u))^r)$, and
		\[
		|\partial_u^r\Omega(m,u)|
		\ll_r T^{-1/4}\sqrt{y_m(u)}
		\left(\frac{T^{-1/2}}{y_m(u)}\right)^{r-1}
		\qquad(r\ge1).
		\]
		Integrating by parts $R$ times with respect to $u$ bounds each term by
		\[
		O_{W,R}\left(h_1T^{-1/8}y_m(t)^{-1/4}
		\left(1+\frac{\sqrt{y_m(t)}}{L_1}\right)^{-R}\right).
		\]
		Taking $R=4$ and summing gives
		\begin{align*}
			&\left|\sum_{y_m(t)>2L_1^4}\epsilon_m
			\int_0^\infty W\left(\frac{u-t}{h_1}\right)\omega(u/T)
			\mathcal A(m,u)\,du\right|\\
			&\qquad\ll_W h_1T^{-1/8}L_1^{-1}
			+h_1T^{-3/8}+T^{-10}.
			\tag{3.11}
		\end{align*}
		Its mean square is $O_W(h_1/L_1^3)+o_W(1)$.
		
		For $1<y_m(t)\le2L_1^4$, the absolute values of the stationary points are $O(T^{1/4}L_1^2)=o(T^{1/3})$, so $\beta$ in (3.6) equals $1$.
		The first derivative of the amplitude with respect to $u$ is $O(T^{-5/8}y_m(u)^{-5/4})$, and the second derivative of the phase with respect to $u$ is $O(T^{-3/4}y_m(u)^{-1/2})$.
		Set $u=t+h_1v$, replace the amplitude by its value at $t$, use the first-order Taylor expansion of the phase, and integrate with respect to $v$. This gives
		\begin{align*}
			\sum_{1<y_m(t)\le2L_1^4}
			&\frac{2\epsilon_m h_1}{((m+1/2)^2-2t/\pi)^{1/4}}\\
			&\times\Re\left[e^{i(\Omega(m,t)-\pi/4)}
			\overline{\widetilde W\left(h_1\operatorname{arcosh}
				\left(\left(m+\frac12\right)\sqrt{\frac{\pi}{2t}}\right)\right)}\right].
			\tag{3.12}
		\end{align*}
		The total error from these replacements is bounded by
		\begin{align*}
			&O_W\left(h_1^2T^{-5/8}\sum_{1<y_m(t)\le2L_1^4}y_m(t)^{-5/4}
			+h_1^3T^{-7/8}\sum_{1<y_m(t)\le2L_1^4}y_m(t)^{-3/4}\right)\\
			&\qquad=O_W(T^{-1/8}L_1^{-2}).
		\end{align*}
		In this range, $y_m(t)/\sqrt T=o(1)$. Taylor expansion gives
		\begin{align*}
			\frac2{((m+1/2)^2-2t/\pi)^{1/4}}
			&=\sqrt2\left(\frac{t}{2\pi}\right)^{-1/8}y_m(t)^{-1/4}
			\left(1+O(T^{-1/2}y_m(t))\right),\\
			\Omega(m,t)
			&=\frac{4\pi}{3}\left(\frac{t}{2\pi}\right)^{1/4}y_m(t)^{3/2}
			+O(T^{-1/4}y_m(t)^{5/2}),\\
			\operatorname{arcosh}\left(\left(m+\frac12\right)\sqrt{\frac{\pi}{2t}}\right)
			&=\left(\frac{t}{2\pi}\right)^{-1/4}\sqrt{y_m(t)}
			+O(T^{-3/4}y_m(t)^{3/2}).
			\tag{3.13}
		\end{align*}
		Substituting into (3.12) and using the boundedness of $\widetilde W$ and its first derivative, we find that the errors sum to
		\[
		O_W\left(T^{-3/8}L_1^6+T^{-1/8}L_1^{12}+T^{-3/8}L_1^7\right)
		=o_W(1).
		\tag{3.14}
		\]
		The resulting main term is $J_1(t)$. Combining (3.2), (3.9), and (3.11)--(3.14), and using $h_1/L_1\to\infty$, we obtain
		\[
		\frac1T\int_T^{2T}|I_1(W;t,h_1)-J_1(t)|^2\,dt
		\ll_W\frac{h_1}{L_1}.
		\tag{3.15}
		\]
	\end{proof}
	
	This error is related to the omitted range $0<y_m(t)\le1$.
	When $1/4\le y_m(t)\le3/4$, the preceding calculation gives
	\[
	I_1(W;t,h_1)-J_1(t)=\epsilon_m V_1(m;t)+o_W(h_1T^{-1/8}).
	\]
	In this case $\widetilde W(h_1\sqrt{y_m(t)}(t/(2\pi))^{-1/4})=1+o_W(1)$.
	Each such interval in $t$ has length of order $\sqrt T$, and the derivative of the phase of the cosine is of order $T^{-1/4}$. Hence the average of the squared cosine is $1/2+o(1)$.
	These intervals occupy a positive proportion of $[T,2T]$, so
	\[
	\frac1T\int_T^{2T}|I_1(W;t,h_1)-J_1(t)|^2\,dt
	\gg_W h_1^2T^{-1/4}=\frac{h_1}{L_1}.
	\]
	Thus the mean-square error in the proposition is of order $h_1/L_1$.

	\subsection{Proof of Proposition 3.2}
	\begin{proof}[Proof]
		Comparing the sum with the integral, we obtain the uniform estimates
		\begin{align*}
			&h_1^2\left(\frac{t}{2\pi}\right)^{-1/4}
			\sum_{1<y_m(t)\le2L_1^4}
			\frac{\left|\widetilde W\left(h_1\sqrt{y_m(t)}
				(t/(2\pi))^{-1/4}\right)\right|^2}{\sqrt{y_m(t)}}\\
			&\qquad=2h_1\int_0^\infty|\widetilde W(v)|^2\,dv+O_W(h_1/L_1)\\
			&\qquad=\sigma_1(T)^2\bigl(1+O_W(L_1^{-1})\bigr),
			\tag{3.16}
		\end{align*}
		\[
		\max_{1<y_m(t)\le2L_1^4}
		\frac{h_1^2(t/(2\pi))^{-1/4}}{\sigma_1(T)^2\sqrt{y_m(t)}}
		\left|\widetilde W\left(h_1\sqrt{y_m(t)}(t/(2\pi))^{-1/4}\right)\right|^2
		\ll_W L_1^{-1}.
		\tag{3.17}
		\]
		
		Fix $k\ge1$ and set
		\begin{align*}
			t=\frac\pi2(\ell+x)^2,\qquad
			&\ell\in\mathbb Z,\quad0\le x<1,\\
			m=\ell+j,\qquad
			&y_m(t)=j+\frac12-x.
			\tag{3.18}
		\end{align*}
		Split the interval at the points where a summation limit changes, so that the indices are fixed on each subinterval. Expanding the $k$th power and collecting terms with the same $j$, we find that the phases that do not cancel completely have the form
		\begin{align*}
			&\frac{4\pi}{3\sqrt2}\sqrt{\ell+x}
			\sum_{\nu=1}^s c_\nu(j_\nu+1/2-x)^{3/2},\\
			&1\le s\le k,\qquad
			c_\nu\in\mathbb Z,\quad0<|c_\nu|\le k,
			\tag{3.19}
		\end{align*}
		where the $j_\nu$ are distinct. Since $1<j_\nu+1/2-x\le2L_1^4$,
		\begin{align*}
			&\left|\det\left(
			\frac{d^r}{dx^r}(j_\nu+1/2-x)^{3/2}
			\right)_{\substack{2\le r\le s+1\\1\le\nu\le s}}\right|\\
			&\qquad\asymp_k
			\prod_{\nu=1}^s(j_\nu+1/2-x)^{-1/2}
			\prod_{\mu<\nu}
			\left|\frac1{j_\nu+1/2-x}-\frac1{j_\mu+1/2-x}\right|
			\gg_k L_1^{-C_k}.
			\tag{3.20}
		\end{align*}
		By cofactor expansion, together with $\ell\asymp\sqrt T$ and $L_1=T^{o(1)}$, we obtain
		\[
		\max_{2\le r\le s+1}
		\left|\frac{d^r}{dx^r}
		\left(\sqrt{\ell+x}
		\sum_{\nu=1}^s c_\nu(j_\nu+1/2-x)^{3/2}\right)\right|
		\gg_k T^{1/4}L_1^{-C_k}.
		\tag{3.21}
		\]
		The derivatives of each order are bounded by $O_k(T^{1/4}L_1^{C_k})$. Subdividing further into $O_k(L_1^{C_k})$ intervals allows us to fix on each interval an order of differentiation satisfying (3.21).
		After factoring $\sqrt T$ out of $dt=\pi(\ell+x)\,dx$, the amplitude and its first derivative are $O_{W,k}(L_1^{C_k})$. The derivative estimate~\cite[Ch.~VIII]{stein} bounds the total contribution of the terms with noncanceling phases by
		\[
		O_{W,k}\left(T^{-1/(4(k+1))}L_1^{C_k}\right)=o_{W,k}(1).
		\tag{3.22}
		\]
		
		In the terms with canceling phases, each index occurs an even number of times. By (3.17), repeated pairings contribute $O_{W,k}(L_1^{-1})$. The remaining terms are given by (3.16) and the number $(2r)!/(2^r r!)$ of pairings. Thus
		\[
		\frac1T\int_T^{2T}\left(\frac{J_1(t)}{\sigma_1(T)}\right)^k\,dt
		=\begin{cases}
			\displaystyle\frac{(2r)!}{2^r r!}+O_{W,k}(L_1^{-1})+o_{W,k}(1),&k=2r,\\
			o_{W,k}(1),&k=2r+1.
		\end{cases}
		\tag{3.23}
		\]
	\end{proof}

	\subsection{Proof of Theorem 1.1}
	\begin{proof}[Proof]
		By Proposition 3.2 and the method of moments~\cite{billingsley}, for $v\in\mathbb R$,
		\[
		\lim_{T\to\infty}\frac1T\int_T^{2T}
		e^{ivJ_1(t)/\sigma_1(T)}\,dt=e^{-v^2/2}.
		\tag{3.24}
		\]
		Proposition 3.1 gives
		\begin{align*}
			&\frac1T\int_T^{2T}
			\left|\frac{I_1(W;t,h_1)-J_1(t)}{\sigma_1(T)}\right|^2\,dt
			\ll_W L_1^{-1}=o_W(1),\\
			&\left|\frac1T\int_T^{2T}e^{ivI_1(W;t,h_1)/\sigma_1(T)}\,dt
			-\frac1T\int_T^{2T}e^{ivJ_1(t)/\sigma_1(T)}\,dt\right|\\
			&\qquad\le |v|\left(\frac1T\int_T^{2T}
			\left|\frac{I_1(W;t,h_1)-J_1(t)}{\sigma_1(T)}\right|^2\,dt\right)^{1/2}
			=o_W(1).
			\tag{3.25}
		\end{align*}
		Thus the characteristic functions converge to $e^{-v^2/2}$. By the continuity theorem~\cite{billingsley}, for every $A\in\mathbb R$,
		\begin{align*}
			&\lim_{T\to\infty}\frac1T\operatorname{meas}
			\left\{t\in[T,2T]:\frac{I_1(W;t,h_1)}{\sqrt{2\pi h_1}\|W\|_2}>A\right\}
			\\
			&\qquad=\frac1{\sqrt{2\pi}}\int_A^\infty e^{-y^2/2}\,dy.
			\tag{3.26}
		\end{align*}
	\end{proof}

	\section{proof of theorem1.2}
	
	\begin{proposition}
		Define
		\[V_2(n;t)=\sqrt 2(2\pi)^{\frac14}h_2t^{-\frac14}\frac{d(n)}{n^{\frac14}}
		\Re\Bigg[e^{i(2\sqrt{2\pi nt}+\frac{\pi}4) }\widetilde W\Bigg(h_2\sqrt{\frac{2\pi n}{t}}\Bigg)\Bigg]\]
		\[J_2(t)= \sum_{1\le n\le L_2^4}(-1)^n V_2(n;t)\]
		Then
		\[\frac1T\int_T^{2T}\Big|I_2(W;t,h_2)-J_2(t)\Big|^2 dt\ll_W \frac {\sqrt T}{L_2^2}\log^3L_2+T^{\frac13}\log^3T\]
	\end{proposition}
	
	\begin{proposition}
		Define $ \sigma_2(T)^2=\frac{16}\pi\|W\|_2^2h_2\log ^3L_2$. Then, for every fixed integer $k\ge1$,
		\[\frac1T\int_T^{2T}\Bigg(\frac{J_2(t)}{\sigma_2(T)}\Bigg)^k dt=\left\{\begin{matrix}
			\frac{k!}{2^{ k/2}( k/2)!} +o_{W,k}(1) ;& k\:even\\
			o_{W,k}(1) ;& k\: odd
		\end{matrix}\right.\]
	\end{proposition}
	\subsection{Proof of Proposition 4.1}
	
	\begin{proof}[Proof]
		Set $N=\lfloor L_2^4\rfloor$. For sufficiently large $T$, we have $N<T^{1/10}$.
		For $m\le T^{1/10}$ and $u\asymp T$, we have
		\[
		\partial_u^2\Psi_2(m,u)\ll\sqrt m\,T^{-3/2},
		\qquad
		\partial_u(m+2u/\pi)^{-1/4}\ll T^{-5/4}.
		\]
		In (2.10), set $u=t+h_2v$, replace the amplitude by its value at $t$, and expand the phase to first order.
		Using the first and second absolute moments of $W$, together with $\sum_{m\le X}d(m)\ll X\log(2X)$ and partial summation, we obtain
		\begin{align*}
			I_2(W;t,h_2)
			={}&2h_2\sum_{m\le T^{1/10}}
			\frac{(-1)^m d(m)}{m^{1/4}(m+2t/\pi)^{1/4}}
			\Re\left[e^{i\Psi_2(m,t)}
			\widetilde W\bigl(h_2\partial_t\Psi_2(m,t)\bigr)\right]\\
			&+O_W\left(h_2T^{-1/2}\log T
			+\bigl(h_2^2T^{-47/40}
			+h_2^3T^{-13/8}\bigr)\log T
			+T^{-10}\right).
			\tag{4.1}
		\end{align*}
		The error introduced by removing $\omega$ and extending the $v$-integral to $\mathbb R$ is included in $O_W(T^{-10})$.
		By (2.8) and (2.27),
		\begin{align*}
			\frac2{(m+2t/\pi)^{1/4}}
			&=\sqrt2(2\pi)^{1/4}t^{-1/4}\bigl(1+O(m/T)\bigr),\\
			\Psi_2(m,t)
			&=2\sqrt{2\pi mt}+\frac\pi4+O(m^{3/2}T^{-1/2}),\\
			\partial_t\Psi_2(m,t)
			&=\sqrt{\frac{2\pi m}{t}}+O(m^{3/2}T^{-3/2}).
			\tag{4.2}
		\end{align*}
		Substituting into (4.1) and using the boundedness of $\widetilde W$ and its first derivative, we find that the total error from these three replacements is
		\[
		O_W\left(\left(
		h_2T^{-43/40}
		+h_2T^{-21/40}
		+h_2^2T^{-61/40}
		\right)\log T\right).
		\tag{4.3}
		\]
		The error in (4.3) and the two terms involving $h_2^2,h_2^3$ in (4.1) are all $O_W(T^{-1/50})$. Thus
		\begin{align*}
			I_2(W;t,h_2)
			={}&\sqrt2(2\pi)^{1/4}h_2t^{-1/4}
			\sum_{m\le T^{1/10}}\frac{(-1)^m d(m)}{m^{1/4}}\\
			&\times\Re\left[e^{i(2\sqrt{2\pi mt}+\pi/4)}
			\widetilde W\left(h_2\sqrt{\frac{2\pi m}{t}}\right)\right]
			+O_W\left(\frac{\log T}{L_2}+T^{-1/50}\right).
			\tag{4.4}
		\end{align*}
		Since $h_2\sqrt{2\pi m/t}\asymp\sqrt m/L_2$, the bound $|\widetilde W(x)|\ll_W(1+|x|)^{-4}$ and partial summation give
		\begin{align*}
			&\sum_{N<m\le T^{1/10}}\frac{d(m)}{m^{1/4}}
			\left|\widetilde W\left(h_2\sqrt{\frac{2\pi m}{t}}\right)\right|\\
			&\qquad\ll_W L_2^4\sum_{m>N}d(m)m^{-9/4}
			\ll_W L_2^4N^{-5/4}\log(2N)
			\ll_W L_2^{-1}\log(2L_2).
			\tag{4.5}
		\end{align*}
		After replacing the upper limit in (4.4) by $N$, the remaining sum is exactly $J_2(t)$. By (4.4) and (4.5), squaring and integrating gives
		\begin{align*}
			&\frac1T\int_T^{2T}
			|I_2(W;t,h_2)-J_2(t)|^2\,dt\\
			&\qquad\ll_W\frac{\log^2T}{L_2^2}
			+T^{-1/25}
			+\frac{\sqrt T}{L_2^4}\log^2(2L_2)\\
			&\qquad\ll_W\frac{\sqrt T}{L_2^2}\log^3L_2
			+T^{1/3}\log^3T.
			\tag{4.6}
		\end{align*}
	\end{proof}

	\subsection{Proof of Proposition 4.2}
	\begin{proof}[Proof]
		Using the estimate~\cite{ramanujan}
		\[
		\sum_{n\le x}d(n)^2
		=\frac{x}{\pi^2}\log^3x+O\bigl(x\log^2(2x)\bigr)
		\tag{4.7}
		\]
		and partial summation, we obtain uniformly
		\begin{align*}
			&\frac{\sqrt{2\pi}\,h_2^2}{\sqrt t\,\sigma_2(T)^2}
			\sum_{n\le L_2^4}\frac{d(n)^2}{\sqrt n}
			\left|\widetilde W\left(h_2\sqrt{\frac{2\pi n}{t}}\right)\right|^2\\
			&\qquad=\frac{16h_2\log^3L_2}{\pi^2\sigma_2(T)^2}
			\int_0^\infty|\widetilde W(v)|^2\,dv
			+O_W\left(\frac1{\log L_2}\right)\\
			&\qquad=1+O_W\left(\frac1{\log L_2}\right).
			\tag{4.8}
		\end{align*}
		
		Expand the $k$th power, with $\varepsilon_j\in\{-1,1\}$ and $n_j\le L_2^4$. For the terms with noncanceling phases, we have
		\[
		\left|\sum_{j=1}^k\varepsilon_j\sqrt{n_j}\right|
		\gg_k L_2^{-2(2^k-1)}.
		\tag{4.9}
		\]
		After one integration by parts, the total contribution of the terms with noncanceling phases is
		\[
		O_{W,k}\left(T^{-1/2}L_2^{C_k}\right)=o_{W,k}(1).
		\tag{4.10}
		\]
		
		Write $n_j=q_jr_j^2$, where $q_j$ is squarefree. By the linear independence over the rationals of the distinct $\sqrt q$~\cite{besicovitch},
		\[
		\sum_{j=1}^k\varepsilon_j\sqrt{n_j}=0
		\quad\Longleftrightarrow\quad
		\sum_{j:q_j=q}\varepsilon_jr_j=0\quad(\forall q).
		\tag{4.11}
		\]
		In what follows, $q$ ranges over the squarefree positive integers with $q\le L_2^4$, and $r\ge1$. Write
		\begin{align*}
			F_q(v;t)={}&\frac{\sqrt2(2\pi)^{1/4}h_2t^{-1/4}}{\sigma_2(T)}
			\sum_{qr^2\le L_2^4}\frac{(-1)^{qr^2}d(qr^2)}{(qr^2)^{1/4}}\\
			&\times\Re\left[e^{i(rv+\pi/4)}
			\widetilde W\left(h_2r\sqrt{\frac{2\pi q}{t}}\right)\right],\\
			\frac{J_2(t)}{\sigma_2(T)}={}&
			\sum_q F_q\left(2\sqrt{2\pi qt};t\right).
			\tag{4.12}
		\end{align*}
		Averaging $v$ over $[0,2\pi]$ independently for each $q$ retains precisely the terms satisfying (4.11). By orthogonality and (4.8),
		\begin{align*}
			\frac1{2\pi}\int_0^{2\pi}F_q(v;t)\,dv&=0,\\
			\sum_q\frac1{2\pi}\int_0^{2\pi}F_q(v;t)^2\,dv
			&=1+O_W\left(\frac1{\log L_2}\right).
			\tag{4.13}
		\end{align*}
		The cases $k=1,2$ follow from (4.8) and (4.10). Henceforth assume $k\ge3$. By $d(n)\ll_k n^{1/(100k)}$ and the decay of $\widetilde W$,
		\begin{align*}
			\sup_v|F_q(v;t)|
			&\ll_{W,k}L_2^{1/(10k)}q^{-1/2},\\
			\frac1{2\pi}\int_0^{2\pi}F_q(v;t)^2\,dv
			&\ll_{W,k}L_2^{-1+1/(10k)}q^{-1/2}.
			\tag{4.14}
		\end{align*}
		Thus, for $3\le s\le k$,
		\begin{align*}
			\sum_q\frac1{2\pi}\int_0^{2\pi}|F_q(v;t)|^s\,dv
			&\le\sum_q\bigl(\sup_v|F_q(v;t)|\bigr)^{s-2}
			\frac1{2\pi}\int_0^{2\pi}F_q(v;t)^2\,dv\\
			&\ll_{W,k}L_2^{-1+(s-1)/(10k)}
			\sum_{q\le L_2^4}q^{-(s-1)/2}\\
			&\ll_{W,k}L_2^{-9/10}\log L_2=o_{W,k}(1).
			\tag{4.15}
		\end{align*}
		In the expansion obtained by averaging independently, the first-order terms vanish, and the terms of order three and higher are $o_{W,k}(1)$ by (4.15).
		By (4.14), the contribution from repeated pairings also tends to zero. Summing the second-order terms over pairings and applying (4.13) gives
		\[
		\frac1T\int_T^{2T}\left(\frac{J_2(t)}{\sigma_2(T)}\right)^k\,dt
		=\begin{cases}
			\displaystyle\frac{(2r)!}{2^r r!}+o_{W,k}(1),&k=2r,\\
			o_{W,k}(1),&k=2r+1.
		\end{cases}
		\tag{4.16}
		\]
	\end{proof}

	\subsection{Proof of Theorem 1.2}
	\begin{proof}[Proof]
		By Propositions 4.1 and 4.2 and the method of moments~\cite{billingsley}, for $v\in\mathbb R$,
		\begin{align*}
			&\frac1T\int_T^{2T}
			\left|\frac{I_2(W;t,h_2)-J_2(t)}{\sigma_2(T)}\right|^2\,dt\\
			&\qquad\ll_W\frac1{L_2}
			+T^{-1/6}L_2\left(\frac{\log T}{\log L_2}\right)^3=o_W(1),\\
			&\lim_{T\to\infty}\frac1T\int_T^{2T}
			e^{ivJ_2(t)/\sigma_2(T)}\,dt=e^{-v^2/2}.
			\tag{4.17}
		\end{align*}
		Hence
		\begin{align*}
			&\left|\frac1T\int_T^{2T}e^{ivI_2(W;t,h_2)/\sigma_2(T)}\,dt
			-\frac1T\int_T^{2T}e^{ivJ_2(t)/\sigma_2(T)}\,dt\right|\\
			&\qquad\le |v|\left(\frac1T\int_T^{2T}
			\left|\frac{I_2(W;t,h_2)-J_2(t)}{\sigma_2(T)}\right|^2\,dt\right)^{1/2}
			=o_W(1).
			\tag{4.18}
		\end{align*}
		By the continuity theorem for characteristic functions~\cite{billingsley}, for every $A\in\mathbb R$,
		\begin{align*}
			&\lim_{T\to\infty}\frac1T\operatorname{meas}
			\left\{t\in[T,2T]:
			\frac{I_2(W;t,h_2)}{\sqrt{(16/\pi)h_2}\|W\|_2\log^{3/2}L_2}>A\right\}\\
			&\qquad=\frac1{\sqrt{2\pi}}\int_A^\infty e^{-y^2/2}\,dy.
			\tag{4.19}
		\end{align*}
	\end{proof}


\begin{thebibliography}{99}
		
		\bibitem{selberg}
		A. Selberg, Contributions to the theory of the Riemann zeta-function,
		\emph{Arch. Math. Naturvid.} \textbf{48} (1946), 89--155.
		
		\bibitem{radziwill}
		M. Radziwi{\l}{\l} and K. Soundararajan, Selberg's central limit theorem for $\log|\zeta(1/2+it)|$,
		\emph{Enseign. Math.} \textbf{63} (2017), 1--19.
		
		\bibitem{montgomery}
		H. L. Montgomery, The pair correlation of zeros of the zeta function,
		in \emph{Analytic Number Theory} (St. Louis, MO, 1972),
		Proc. Sympos. Pure Math., vol.~24, American Mathematical Society, Providence, RI, 1973, 181--193.
		
		\bibitem{keatingsnaith}
		J. P. Keating and N. C. Snaith, Random matrix theory and $\zeta(1/2+it)$,
		\emph{Comm. Math. Phys.} \textbf{214} (2000), 57--89. doi:10.1007/s002200000261.
		
		\bibitem{bui}
		H. M. Bui, N. Evans, S. Lester, and K. Pratt, Weighted central limit theorems for central values of $L$-functions,
		\emph{J. Eur. Math. Soc.} \textbf{27} (2025), 2477--2529. doi:10.4171/JEMS/1417.
		
		\bibitem{sound}
		K. Soundararajan, The distribution of values of zeta and $L$-functions,
		in \emph{Proceedings of the International Congress of Mathematicians 2022}, vol.~2,
		EMS Press, Berlin, 1260--1310. doi:10.4171/ICM2022/148.
		
		\bibitem{lean}
		A. V. Sutherland, \emph{Verification files for the Lean proof of the Riemann Hypothesis},
		Massachusetts Institute of Technology, November 27, 2026.
		\url{https://math.mit.edu/~drew/grh/}.
		
		\bibitem{ivic}
		A. Ivi\'c, \emph{The Theory of Hardy's $Z$-Function},
		Cambridge University Press, Cambridge, 2013.
		
		\bibitem{fourier}
		E. M. Stein and R. Shakarchi, \emph{Fourier Analysis: An Introduction},
		Princeton Lectures in Analysis, vol.~1, Princeton University Press, Princeton, NJ, 2003.
		
		\bibitem{nist}
		F. W. J. Olver, D. W. Lozier, R. F. Boisvert, and C. W. Clark (eds.),
		\emph{NIST Handbook of Mathematical Functions}, Cambridge University Press, Cambridge, 2010.
		
		\bibitem{stein}
		E. M. Stein, \emph{Harmonic Analysis: Real-Variable Methods, Orthogonality, and Oscillatory Integrals},
		Princeton Mathematical Series, vol.~43, Princeton University Press, Princeton, NJ, 1993.
		
		\bibitem{jutila}
		M. Jutila, \emph{Lectures on a Method in the Theory of Exponential Sums},
		Tata Institute of Fundamental Research Lectures on Mathematics and Physics, vol.~80,
		Springer-Verlag, Berlin, 1987.
		
		\bibitem{iwaniec}
		H. Iwaniec, \emph{Spectral Methods of Automorphic Forms}, 2nd ed.,
		Graduate Studies in Mathematics, vol.~53, American Mathematical Society, Providence, RI, 2002.
		
		\bibitem{billingsley}
		P. Billingsley, \emph{Probability and Measure}, 3rd ed., John Wiley \& Sons, New York, 1995.
		
		\bibitem{ramanujan}
		S. Ramanujan, Some formulae in the analytic theory of numbers,
		\emph{Messenger of Math.} \textbf{45} (1916), 81--84.
		
		\bibitem{besicovitch}
		A. S. Besicovitch, On the linear independence of fractional powers of integers,
		\emph{J. London Math. Soc.} \textbf{15} (1940), 3--6. doi:10.1112/jlms/s1-15.1.3.
		
	\end{thebibliography}
\end{document}